\documentclass[11pt,letterpaper]{article}

\usepackage[utf8]{inputenc}
\usepackage[margin=1in]{geometry}
\usepackage{amsmath,amssymb}
\usepackage{amsthm}
\usepackage{tikz}
\usepackage{cite}
\usepackage[hidelinks]{hyperref}
\theoremstyle{plain}
\newtheorem{theorem}{Theorem}[section]
\newtheorem{lemma}[theorem]{Lemma}
\newtheorem{proposition}[theorem]{Proposition}
\newtheorem{corollary}[theorem]{Corollary}
\theoremstyle{definition}
\newtheorem{definition}[theorem]{Definition}
\newtheorem{example}[theorem]{Example}
\definecolor{ink}{RGB}{23,50,65}
\definecolor{sea}{RGB}{0,94,89}
\definecolor{rust}{RGB}{147,60,27}
\numberwithin{equation}{section}
\title{\bfseries Palette Orders, a Local Reed-Type Inequality,\\
       and the Berge--F\"{u}redi Bound}
\author{Thomas Murff\textsuperscript{1,2} \qquad Xerxes D. Arsiwalla\textsuperscript{2}\\[5pt]
\raisebox{-15pt}[0pt][0pt]{\small\itshape\shortstack[c]{%
\textsuperscript{1}University of Montana, MT, USA\\[1pt]
\textsuperscript{2}Wolfram Institute for Computational Foundations of Science, IL, USA}}}
\date{}
\hypersetup{pdftitle={Palette orders, a local Reed-type inequality, and the Berge-Furedi bound},
            pdfauthor={Thomas Murff and Xerxes D. Arsiwalla}}
\begin{document}
\setlength{\abovedisplayskip}{5.5pt plus 2pt minus 2pt}
\setlength{\belowdisplayskip}{5.5pt plus 2pt minus 2pt}
\setlength{\abovedisplayshortskip}{3pt plus 1pt}
\setlength{\belowdisplayshortskip}{4pt plus 2pt}

\maketitle
\setlength{\topsep}{5pt plus 1pt minus 1pt}
\vspace{-0.0pc}

\begin{abstract}
For finite linear $k$-uniform hypergraphs with $k\geq4$, we prove the Berge--F\"uredi bound and characterize equality. Moreover, we show that every finite simple graph $G$ satisfies
$\chi(G)\leq\lceil\frac34(\Delta(G)+1)+\frac14\omega(G)\rceil$,
and give a local bound in which the degree and clique number are taken at the same vertex.

We ask which palette inclusions persist as we move a private color from one hyperedge to another. By keeping track of the hyperedges supplying the colors, we recover, in a single intersection graph, comparisons made in different colorings. For the families we record, we show that equal traces give cliques and that classes with adjacent representatives are completely joined. We then count the comparisons in one incidence matrix.

\end{abstract}

\section{Introduction}

Consider a finite linear hypergraph $H=(V,E)$, i.e., distinct hyperedges meet in at most one vertex, and suppose $|e|\geq2$ for each $e\in E$.
The \emph{chromatic index} $q(H)$ is the least number of colors needed to give intersecting hyperedges distinct colors.

In the $2$-section $[H]_2$, two distinct vertices are adjacent if they belong to a common hyperedge.
In the intersection graph $G_H$, two distinct hyperedges are adjacent if they have a common vertex.
Thus $q(H)=\chi(G_H)$.
Write $d_H(u)$ for the number of hyperedges containing $u$, and put $\Delta=\Delta(H)$.
By linearity,
\begin{equation}\label{degrees}
 d_2(u):=d_{[H]_2}(u)=\sum_{e\ni u}(|e|-1),\qquad
 d_E(e):=d_{G_H}(e)=\sum_{u\in e}(d_H(u)-1).
\end{equation}
Indeed, the sets $e\setminus\{u\}$ for $e\ni u$ are disjoint, and each neighbor of $e$ meets $e$ just once.

The Berge--F\"uredi conjecture \cite{Berge,Furedi,BFH} asserts that $q(H)\leq\Delta([H]_2)+1$.
If $H$ is $k$-uniform, i.e., every hyperedge has size $k$, then $\Delta([H]_2)=(k-1)\Delta$.

\begin{theorem}\label{main}
For every finite linear $k$-uniform hypergraph $H$ with $k\geq4$,
\[
                            q(H)\leq(k-1)\Delta+1.
\]
Equality holds if and only if $\Delta=k$ and some component of $H$ is a projective plane of order $k-1$.
\end{theorem}

The $k^2-k+1$ hyperedges of the plane intersect pairwise.
Outside the stated equality case, $(k-1)\Delta$ colors suffice.
Thus for $V\ne\varnothing$ we have $q(H)\leq |V|$, with equality precisely when $H$ itself is such a plane.
Indeed, $\Delta([H]_2)+1\leq |V|$, and equality throughout forces the plane to contain all $|V|=k^2-k+1$ vertices.

Bretto, Faisant and Hennecart \cite[Theorem~1]{BFH} proved the uniform bound for $\Delta\leq k+1$, since their hypothesis becomes $k^2\geq(k-1)\Delta+1$.
At $\Delta=k+1$ we show that $(k-1)\Delta$ colors already suffice.
For fixed $k$ as $\Delta\to\infty$, the estimate $q(H)=(1+o(1))\Delta$ follows from Pippenger and Spencer \cite{PS} in the nearly regular case and Kahn \cite{Kahn} in general.
For the Erd\H{o}s--Faber--Lov\'asz bound $q(H)\leq |V|$ for all linear hypergraphs of sufficiently large order, see \cite{EFL}.

\subsection{The graph bound}

The conjectured bound comes from $[H]_2$, whereas the hyperedges competing with $e$ for a color are its neighbors in $G_H$.
The degree $d_E(e)$ counts these competitors, while a clique through $e$ consists of $e$ and a family of competitors that also intersect one another. We use both counts at the same hyperedge.

For a finite simple graph $G$, let $d(v)=d_G(v)$ and let $\omega(v)$ be the largest size of a clique containing $v$.
Write $\Lambda=\Delta(G)$ and $\omega=\omega(G)$ for the respective maxima, taking empty maxima to be zero.
Reed \cite{Reed} conjectured that
\begin{equation}\label{epsilon}
 \chi(G)\leq\left\lceil(1-\varepsilon)(\Lambda+1)+\varepsilon\omega\right\rceil
\end{equation}
holds for $\varepsilon=1/2$, and proved it for some absolute $\varepsilon>0$.
King \cite{KingThesis} proposed the local form, evaluating the expression at $d(v),\omega(v)$ before taking the maximum over $v$.

\begin{theorem}[Local bound]\label{reed}
For every finite simple graph $G$,
\begin{equation}\label{quarter}
 \chi(G)\leq\max_{v\in V(G)}
      \left\lceil\frac34\left(d(v)+\left\lceil\frac{\omega(v)}3\right\rceil\right)\right\rceil .
\end{equation}
\end{theorem}

\begin{corollary}\label{global}
For every finite simple graph $G$,
\[
 \chi(G)\leq\max_{v\in V(G)}
 \left\lceil\frac{3(d(v)+1)+\omega(v)}4\right\rceil
 \leq\left\lceil\frac34(\Lambda+1)+\frac14\omega\right\rceil .
\]
In particular, \eqref{epsilon} holds with $\varepsilon=1/4$.
\end{corollary}
\begin{proof}
Use $3\lceil\omega(v)/3\rceil\leq\omega(v)+2$ in \eqref{quarter}, then take the two maxima separately.
\end{proof}

To see the gain from keeping the two parameters together, connect $K_{10}$ and $K_{12,12}$ by a single edge. The endpoints have $(d(v),\omega(v))=(10,10)$ and $(13,2)$. The local bound in Corollary~\ref{global} gives eleven, while taking the maxima separately gives thirteen.

For earlier bounds see \cite{KR,BPP,Half}, and for a local list-coloring result see \cite{KP}.
For sufficiently large $\Lambda$, Hurley, de Joannis de Verclos and Kang \cite[Theorem~1.10 and Section~3.2]{HJK} obtain $0.119$ using a sparsity estimate announced by Delcourt and Postle \cite{DP}, and $0.113$ without it.
Corollary~\ref{global} has no lower bound on $\Lambda$.

\paragraph{The question behind the proof.}
If $N$ colors do not suffice, but we can color all hyperedges except $x$ with them, then $x$ must meet a hyperedge of every color. Give $x$ a private color $*$, and suppose we can move it to $y$. Now $y$ meets every ordinary color, but the hyperedges supplying those colors may have changed. Which comparisons in the palette order of \cite{MA} can we recover simultaneously?

We use minimum partitions in the tradition of \cite{Lovasz,Mozhan,KRS,CR}. Within one coloring, an exchange moves the private color through a clique or an odd cycle. To compare different colorings, we record one for each omission we reach, and keep the original label of a component when its members change. Theorem~\ref{mover} shows that the resulting classes are cliques and that classes with adjacent representatives are completely joined. Grouping the colors in triples gives Theorem~\ref{reed}, while pairs give the odd cycle criterion we use for uniformity four.

\section{The order on palettes}\label{palettes}

Let $\bar C:D\longrightarrow C$ be a proper coloring of $D\subseteq E$.
As in \cite{MA}, put
\[
 P(u)=\{\bar C(e):u\in e\in D\},\qquad P(f)=\bigcup_{u\in f}P(u),\qquad
 X_c=\{u\in V:c\in P(u)\}.
\]
We write $u\,\theta\,v$ when $P(u)=P(v)$ and order the classes $[u]_\theta$ by palette inclusion.
By definition, $u\in X_c$ if and only if $c\in P(u)$. Thus $P(u)$ lists the colors at $u$, while $X_c$ lists the vertices carrying $c$.
In particular, a color $c$ is forbidden on every $f\in\mathcal T\subseteq E\setminus D$ precisely when
\begin{equation}\label{forbidden}
                X_c\cap f\ne\varnothing\qquad(f\in\mathcal T).
\end{equation}
We use this observation to extend a coloring over a projective plane in Section~\ref{uniform}.

For $E\ne\varnothing$, fix an optimal coloring of $E$, choose a vertex $v$ of maximum $2$-section degree, and let $B$ consist of the colors missing at $v$.
Since $|P(v)|=d_H(v)$, the conjectured bound reads $|B|-1\leq\operatorname{cap}(v)$, where $\operatorname{cap}(v)=d_2(v)-d_H(v)$.
In particular, the extra color is needed exactly when $|B|=\operatorname{cap}(v)+1$ in Theorem~\ref{main}.

\subsection{Which comparisons survive restriction?}

Erasing a set $S$ of colors creates a new inclusion $P(u)\setminus S\subseteq P(v)\setminus S$, a \emph{border pair}, precisely when $\varnothing\ne P(u)\setminus P(v)\subseteq S$.
For instance, $\{a,b\}$ and $\{b,c\}$ are incomparable, but erasing $a$ gives $\{b\}\subseteq\{b,c\}$.

When the coloring itself changes, two hyperedges may see the same color on different members of its color class. To distinguish them, we retain the hyperedges supplying the colors. For $L\subseteq E$, the \emph{trace} of $y\in E$ on $L$ is
\[
               T_L(y)=\bigcup_{u\in y}\{e\in L:u\in e\}=\{e\in L:e\cap y\ne\varnothing\}.
\]

For $L\subseteq D$, applying $\bar C$ to $T_L(y)$ gives the colors supplied by $L$. An inclusion of traces therefore gives an inclusion of palettes. The converse holds if $\bar C$ is injective on $L$, but can fail when two hyperedges carry the same color.

In a graph $G$, we say that $x$ and $y$ \emph{meet} if $x=y$ or $xy\in E(G)$.
Thus $T_L(y)=N_G[y]\cap L$, where $N_G[y]=N_G(y)\cup\{y\}$. We include $y$ when $y\in L$, just as a hyperedge intersects itself in $G_H$.

\begin{definition}\label{admissible}
Let $W\subseteq L\subseteq V(G)$.
We call $(W,L)$ \emph{admissible} if every $y\in L$ has a representative $p(y)\in W$ with $T_W(y)=T_W(p(y))$, and
\begin{equation}\label{reflect}
   T_W(a)\subseteq T_W(y)\quad\Longleftrightarrow\quad
   T_L(a)\subseteq T_L(y)\qquad(a\in W,\ y\in L).
\end{equation}
We take $p(a)=a$ for $a\in W$.
\end{definition}

The reverse implication follows by intersecting both sides with $W$. The forward implication is the one we need to prove. It says that whenever $y$ meets every member of $W$ met by $a$, it also meets every member of $L$ met by $a$. The existence of representatives alone does not guarantee this.
For example, let two disjoint hyperedges each meet all three members of a pairwise intersecting triple $W$.
On $W$ all five traces agree, but on the whole family a member of $W$ meets all five, whereas each of the two outside hyperedges misses the other.

\begin{proposition}[Lifting to a whole class]\label{adj}
Suppose the representatives exist.
Then $(W,L)$ is admissible if and only if, for $x,y\in L$,
\[
                   p(x)\text{ meets }p(y)\quad\Longrightarrow\quad x\text{ meets }y.
\]
\end{proposition}
\begin{proof}
Put $B_a=\{x\in L:T_W(x)=T_W(a)\}$ for $a\in W$.
For $a\in W$, a vertex $x$ meets $a$ precisely when $p(x)$ does. Thus the full trace of $a$ consists of all classes represented in its restricted trace,
\begin{equation}\label{union}
                T_L(a)=\bigcup_{b\in T_W(a)}B_b\qquad(a\in W).
\end{equation}
If \eqref{reflect} holds, taking $a=p(y)$ gives $T_L(p(y))\subseteq T_L(y)$.
Thus if $p(x)$ meets $p(y)$, then $x$ meets $p(y)$ and hence $y$.

Conversely, assume the stated implication.
Every $x$ meeting $p(y)$ has $p(x)$ meeting $p(y)$, so $x$ meets $y$.
Thus $T_L(p(y))\subseteq T_L(y)$.
If $T_W(a)\subseteq T_W(y)=T_W(p(y))$, taking unions in \eqref{union} gives
$T_L(a)\subseteq T_L(p(y))\subseteq T_L(y)$, as required.
\end{proof}

\paragraph{The two orders.}
Order the traces $\{T_L(y):y\in L\}$ and $\{T_W(y):y\in L\}$ by inclusion.
Restriction sends a full trace $Y$ to $\rho(Y)=Y\cap W$. In the other direction, every restricted trace has the form $U=T_W(a)$ for some $a\in W$, so put $j(U)=T_L(a)$. By \eqref{union} the choice of $a$ makes no difference.
For an admissible pair, \eqref{reflect} reads
\[
                  j(U)\subseteq Y\quad\Longleftrightarrow\quad U\subseteq\rho(Y).
\]
Thus $j$ is left adjoint to $\rho$, and the two maps form a Galois connection. In particular, among all full traces with the same restriction as $Y$, the least one is $j\rho(Y)$. Our task is to find $W$ and $L$ for which an inclusion after restriction lifts to an inclusion on $L$.

\section{Moving the private color}\label{moves}

Suppose $\chi(G)>N$, where $N\geq2$, and choose an induced subgraph $F$ minimal under vertex deletion with $\chi(F)>N$.
For each $x$, minimality gives an $N$-coloring of $F-x$, and one more color suffices for $x$. Thus $\chi(F)=N+1$.
In $G_H$ we are simply choosing a minimal subfamily that requires more than $N$ colors.

Fix a partition of the $N$ ordinary colors into disjoint groups $C_0,C_1,\dots,C_t$, where $|C_j|=s_j\geq2$ for $j\geq1$ and $C_0$ contains the remaining colors.
A \emph{state} $\pi$ consists of an omission $x$ and a proper coloring $\varphi$ of $F-x$ with the $N$ colors.
We give $x$ the private color $*$, outside all the groups, and write $D_j=D_j(\pi)=\varphi^{-1}(C_j)$ for the corresponding parts.

Every ordinary color occurs at a neighbor of $x$, since otherwise we could give $x$ the missing color.
Thus $x$ is a \emph{strong representative}, i.e., its closed neighborhood sees every color.
In the hypergraph, for $c\ne *$, each $u\in x\cap X_c$ accounts for one hyperedge of color $c$ meeting $x$. Properness gives uniqueness at $u$, and linearity prevents counting the same hyperedge twice.
Thus the number of repeated crossings at $x$ is $\sum_{c\ne *}(|x\cap X_c|-1)=d_F(x)-N$.

For $B\subseteq V(F)$ write $d_B(y)=|N_F(y)\cap B|$.
Group $j\geq1$ is \emph{tight} at $x$ if $d_{D_j}(x)=s_j$, i.e., each of its colors occurs just once around $x$.
Grouping the repeated occurrences by parts, we have
\[
                 d_F(x)-N=\sum_{j=0}^t\big(d_{D_j}(x)-|C_j|\big).
\]
Since the groups are disjoint, a color in $C_j$ can occur only in $D_j$. Each summand is therefore nonnegative, and each nontight group among $1,\ldots,t$ uses at least one of the $d_F(x)-N$ repetitions. Hence the number of tight groups is at least
\begin{equation}\label{weight}
                    t+N-d_F(x)\geq w(x):=t+N-d_G(x).
\end{equation}

\subsection{Exchanges and transfers}

Reserve one color $r_j\in C_j$ for each $j\geq1$.
Over \emph{all} states, including all choices of the omission, minimize lexicographically
\begin{equation}\label{potential}
 \Phi(\pi)=\left(\sum_{j=1}^t|\varphi^{-1}(r_j)|,\quad
                         \sum_{j=1}^t|E(F[D_j])|\right).
\end{equation}
Thus we first minimize the number of vertices receiving reserved colors and, subject to this, the number of edges within the parts $D_j$, $j\geq1$. An \emph{exchange} moves the omission, preserving color multiplicities. A \emph{transfer} moves a colored vertex to another part, keeping the omission fixed. We use the second count to justify exchanges, and the first to rule out a transfer.

\begin{lemma}[Exchange]\label{exchange}
In a minimum state let $j$ be tight at $x$, put $s=s_j$, and let $W$ be the component of $x$ in $F[D_j\cup\{x\}]$.
Then $W$ induces an odd cycle if $s=2$, and a $K_{s+1}$ if $s\geq3$.
We may omit any member of $W$ in place of $x$, retaining the minimum and changing no color outside $W$.
\end{lemma}
\begin{proof}
Put $J=D_j\cup\{x\}$.
For a neighbor $z$ of $x$ in $D_j$, interchange the colors of $x$ and $z$.
This is proper, since $z$ alone supplies its color at $x$.
The first count in \eqref{potential} is unchanged, and the second changes by
\[
            |E(F[J\setminus\{z\}])|-|E(F[J\setminus\{x\}])|=s-d_J(z).
\]
The new omission $z$ sees all $s$ colors of $C_j$ in $J\setminus\{z\}$, so $d_J(z)\geq s$. Since the first count has not changed, minimality gives $s-d_J(z)\geq0$.
Hence the new state is minimum, $j$ is again tight, and adjoining the omission to the part recovers the same $J$.

Repeating along paths from $x$ shows that every vertex of $W$ can be omitted and has degree $s$ in $F[W]$.
An $s$-coloring of $F[W]$ from $C_j$ would complete an $N$-coloring of $F$, since $W$ has no edges to the rest of $J$ and no other part uses $C_j$.
Thus for $s=2$ the cycle is odd, possibly a triangle, and for $s\geq3$ Brooks' theorem \cite{Brooks} gives $K_{s+1}$.
\end{proof}

\paragraph{Cells and targets.}
We want to permute colors on a portion of $D_j$ without changing either count in \eqref{potential}. Taking a whole component of $F[D_j]$ makes the permutation proper, since no edge of $F[D_j]$ leaves it. If the colors of $C_j$ occur equally often there, the permutation also preserves their multiplicities. We call such a component a \emph{cell}.

Write $A+x=A\cup\{x\}$ and $A-x=A\setminus\{x\}$. For a tight group $j$, its \emph{target} is $W-x$ in Lemma~\ref{exchange}. This is a cell, since deleting $x$ leaves a clique with one vertex of each color, or an even number of vertices on a path with alternating colors. All $s_j$ neighbors of $x$ in $D_j$ lie there. An exchange to $a\in W-x$ replaces $W-x$ by $W-a$, leaving every other component unchanged, even when several swaps along the path are needed.

\begin{lemma}[Transfer]\label{transfer}
In a minimum state let $y$ belong to a cell of $D_i$, and let $j\ne i$, with $i,j\geq1$.
If all neighbors of $y$ in $D_j$ belong to cells, there is a cell $K$ of $D_j$ that supplies every color of $C_j$ at $y$.
In particular, $y$ meets at least $s_j$ members of $K$.
\end{lemma}
\begin{proof}
Suppose each cell $K$ of $D_j$ misses some color $\gamma_K\in C_j\setminus\varphi(T_K(y))$ at $y$.
These missing colors may differ.
Since $s_j\geq2$, choose a single $c_0\in C_j\setminus\{r_j\}$, and within each $K$ permute the colors to send $\gamma_K$ to $c_0$.
These permutations are independent, since the cells are distinct components of $F[D_j]$.
Now $c_0$ is available at $y$, since all its neighbors in $D_j$ lie in cells.

In the cell of $D_i$ containing $y$, permute the colors to give $y$ the reserved color $r_i$.
So far all color multiplicities are unchanged, since in each cell the classes have equal sizes.
Now transfer $y$ to $D_j$ by giving it $c_0$. We lose one occurrence of $r_i$ and gain none of $r_j$, contradicting the first minimum in \eqref{potential}, regardless of the change in the second count.
\end{proof}

\section{Recording the omissions and lifting the comparisons}\label{record}

Suppose a tight part has target $\{a,b,c\}$ at $x$.
After exchanging $x$ with $a$, the cell becomes $\{x,b,c\}$.
If this cell is a target at a later omission $y$, then $y$ meets $x,b,c$. Why should it also meet $a$?

Fix an initial minimum state and label each cell by its original vertex set $A$. The label stays in its part. We write $A[\pi]$ for the set of vertices occupying that cell in a state $\pi$ reached by exchanges. In the example the label stays $A=\{a,b,c\}$, while $A[\pi]=\{x,b,c\}$ after the exchange. We say that $A$ is a target in $\pi$ if its current occupants form the target of a tight group.

\begin{theorem}[Recording and lifting]\label{mover}
Suppose $\chi(G)>N$, and start with a minimum state of $F$ omitting $x_0$.
There is a family $\mathcal A$ of pairwise disjoint original cells, with a recorded state $\pi_y$ omitting each member $y$ of
\begin{equation}\label{decomp}
                       R=\{x_0\}\sqcup\bigsqcup_{A\in\mathcal A} A.
\end{equation}
For $A\in\mathcal A$ let $L_A=\{y\in R:A\text{ is a target in }\pi_y\}$. Then
\begin{equation}\label{rows}
                    |\{A\in\mathcal A:y\in L_A\}|\geq w(y)\qquad(y\in R).
\end{equation}
Moreover, for each $A$ in part $j$ there exists $b_A\in R\setminus A$ such that $W_A=A+b_A$ is contained in $L_A$ and $(W_A,L_A)$ is admissible.
The graph induced by $W_A$ is an odd cycle if $s_j=2$, and a $K_{s_j+1}$ if $s_j\geq3$.

In particular, vertices of $L_A$ with the same trace on $W_A$ form a clique, and classes with adjacent representatives are completely joined, i.e., every member of one meets every member of the other. Thus $L_A$ is a clique when $W_A$ is a clique. On a longer odd cycle the conclusion applies to consecutive classes.
\end{theorem}

\subsection{One coloring for each omission}

Record the initial state $\pi_{x_0}$, with no label selected.
Whenever some recorded state $\pi_b$ has a target with an unselected label $A$, select $A$ and put
\[
                       b_A=b,\qquad W_A=A+b.
\]
Since this is the first time we use $A$, the cell still has its original occupants.
For each $a\in A$, exchange $b$ with $a$ starting from $\pi_b$, and record the resulting state $\pi_a$.
These records are children of $\pi_b$ in a rooted tree. We start afresh from $\pi_b$ for each child, and select the label $A$ only once in the entire tree. It can still be a target in many records.

\begin{lemma}[The recorded states]\label{invariant}
At each stage the recorded omissions are distinct, and their set $R$ is given by \eqref{decomp} for the labels selected so far.
Every record is a minimum state.
The remainder $D_0$ and its coloring, all unselected cells, and all components outside the cells are unchanged.
For each record $\pi_z$,
\begin{equation}\label{partition}
                      R\setminus\{z\}=\bigsqcup_{A\in\mathcal A}A[\pi_z].
\end{equation}
For each selected $A$, there is a unique $p_A(z)\in W_A$ such that
\begin{equation}\label{views}
       A[\pi_z]=W_A-p_A(z),\qquad p_A(a)=a\quad(a\in W_A).
\end{equation}
\end{lemma}
\begin{proof}
By Lemma~\ref{exchange}, an exchange replaces one cell by a cell in the same part, preserves the minimum, and leaves every other component unchanged.
Thus no label is created or lost.
In particular, a label that has not been selected still contains its original members in every record.
None of them has yet been omitted.
Selecting $A$ therefore adds exactly the new omissions in $A$, which proves \eqref{decomp} by induction.

To see where these vertices are in a particular coloring, follow the path from the root to $\pi_z$.
Write the successive omissions and the labels used as
\[
         x_0=z_0 \ \xrightarrow{A_0}\ z_1
          \ \xrightarrow{A_1}\ \cdots\
          \xrightarrow{A_{m-1}}\ z_m=z.
\]
When we use $A_i$, we remove $z_{i+1}\in A_i$ and insert $z_i$.
No label is selected twice, so this is the only change to $A_i$ along the path.
Consequently,
\[
 A_i[\pi_z]=(A_i-z_{i+1})+z_i=W_{A_i}-z_{i+1}
       \qquad(0\leq i<m).
\]
Every other label still has its original occupants in $\pi_z$.
Thus each earlier omission $z_i$ now belongs to the cell under $A_i$, and every member of $R$ off the path remains in its original cell.
Only $z$ is absent.
This proves \eqref{partition}, including the case of the empty path.

Here $p_A(z)$ denotes the one member of $W_A$ missing from $A[\pi_z]$. If the path uses $A_i=A$, that member is $z_{i+1}$.
If the path does not use $A$, it is $b_A$.
In particular, it is $a$ in $\pi_a$ for each $a\in A$, and $b_A$ in $\pi_{b_A}$.
This proves \eqref{views}.
\end{proof}

\begin{example}\label{seven}
Take $F=K_7$ with two triples of colors.
Select $A=\{a,b,c\}$ at $x_0$ and $B=\{d,e,f\}$ at $a$.
The tree shows the omissions, and the table gives the occupants of each cell in all seven records.
\[
\begin{array}{c@{\hspace{1cm}}c}
\begin{tikzpicture}[baseline={([yshift=-.5ex]current bounding box.center)},every node/.style={font=\small},x=.78cm,y=.97cm]
\node (x) at (0,2) {$x_0$};
\foreach \p/\i in {a/-1.3,b/0,c/1.3}{
  \node (\p) at (\i,1) {$\p$};
  \draw[sea,thick] (x)--(\p);}
\foreach \p/\i in {d/-2.6,e/-1.3,f/0}{
  \node (\p) at (\i,0) {$\p$};
  \draw[rust,thick] (a)--(\p);}
\node[sea] at (1.46,1.62) {$A$};
\node[rust] at (-2.82,.68) {$B$};
\end{tikzpicture}
&
\begin{array}{c|c|c|c}
\text{record}&\text{omission}&A[\pi]&B[\pi]\\ \hline
\pi_{x_0}&x_0&\{a,b,c\}&\{d,e,f\}\\
\pi_a&a&\{x_0,b,c\}&\{d,e,f\}\\
\pi_b&b&\{x_0,a,c\}&\{d,e,f\}\\
\pi_c&c&\{x_0,a,b\}&\{d,e,f\}\\
\pi_d&d&\{x_0,b,c\}&\{a,e,f\}\\
\pi_e&e&\{x_0,b,c\}&\{a,d,f\}\\
\pi_f&f&\{x_0,b,c\}&\{a,d,e\}
\end{array}
\end{array}
\]
Along $x_0,a,d$, we put $x_0$ under $A$ and then $a$ under $B$.
Thus $p_A(d)=a$ and $p_B(d)=d$. In contrast, the path to $\pi_b$ never uses $B$, so $B[\pi_b]=B$ and $p_B(b)=a$.
The two cells are originally disjoint, although $W_A$ and $W_B$ share $a$.
\end{example}

The procedure terminates, since each step selects a new label.
Every tight group in $\pi_y$ now gives a distinct selected target, proving \eqref{rows} by \eqref{weight}.
Lemma~\ref{exchange} gives the asserted form of $F[W_A]$.
Moreover, $A$ is a target at $b_A$ by selection, and at each $a\in A$ by the reverse exchange, so $W_A\subseteq L_A$.

\subsection{Why the contacts return to the same cell}

Fix a selected $A$ in part $j$, and write $W=W_A$, $L=L_A$, $p=p_A$, $s=s_j$.
By a \emph{contact} of $y$ we mean a neighbor of $y$ in $F$, excluding $y$ itself.
For $y\in L\setminus W$, all $s$ contacts in $D_j(\pi_y)$ lie under $A$.
In $\pi_z$, with $z\ne y$, the vertex $y$ is colored. We now show that the cell under $A$ must still supply at least $s$ contacts of $y$, even if $A$ is no longer a target.

\begin{lemma}[Return]\label{return}
Let $y\in L\setminus W$. For every $z\in R\setminus\{y\}$,
\[
                       |N_F(y)\cap A[\pi_z]|\geq s.
\]
If $A$ is a target in $\pi_z$, the inequality still holds for its occupants after one further exchange into this cell.
\end{lemma}
\begin{proof}
We use $\pi_y$ to locate the contacts of $y$, and $\pi_z$ to apply transfer. In comparing the two records, \eqref{views} gives, for \emph{each} selected label $B$,
\[
 |B[\pi_z]\setminus B[\pi_y]|\leq1,\qquad
 |B[\pi_y]\setminus B[\pi_z]|\leq1,
\]
since both sets of occupants are obtained from $W_B$ by deleting one member.

\emph{Where is $y$ in $\pi_z$?} By \eqref{partition}, $y$ belongs to a selected cell, hence to a part $D_i(\pi_z)$ with $i\geq1$.
By \eqref{views}, $A[\pi_y]$ and $A[\pi_z]$ differ by at most one replacement, so at least $s-1\geq1$ of the contacts of $y$ remain under $A$.
If $i=j$, this adjacency would put $y$ in the same component of $F[D_j(\pi_z)]$ as that contact.
This would give $y\in A[\pi_z]\subseteq W$, contrary to our choice of $y$.
Thus $i\ne j$.

\emph{Which cell in part $j$ can supply $s$ contacts?} In part $j$, every component that is not a cell, as well as every unselected cell, is the same in $\pi_y$ and $\pi_z$.
Hence $y$ has no neighbor in any of them.
For each other selected label $B$ in part $j$, $y$ missed all of $B[\pi_y]$. Hence only the one possible new member of $B[\pi_z]$ can meet $y$, even if that member previously belonged to $A$.

\emph{Applying transfer.} All neighbors of $y$ in $D_j(\pi_z)$ now lie in cells. By Lemma~\ref{transfer}, one of these cells supplies at least $s$ contacts. Since $s\geq2$, only the cell under $A$ can do so.

\emph{One further exchange.} If $A$ is a target at $z$, exchange $z$ into this cell. The state remains minimum, the cell of $y$ in part $i$ is unchanged, and so is every other component of part $j$. Transfer therefore applies again. We need neither a record of the new state nor the inclusion of the new occupants in $W$.

\end{proof}

\subsection{Recovering the two intersections}

\begin{proof}[Completion of the proof of Theorem~\ref{mover}]
In both comparisons below, we start with exactly $s$ contacts of $y$ and replace one of them.
By Lemma~\ref{return}, $y$ must meet the incoming vertex.

\paragraph{Why does $p(y)$ represent $y$?}
For $y\in W$ we have $p(y)=y$.
Suppose $y\in L\setminus W$, put $a=p(y)$, and let $U=W-a$.
The two graphs induced on $U+a$ and $U+y$ are both $s$-regular.
The first is the graph we obtained at the selection of $A$, while the second is obtained by adjoining $y$ to its target $A[\pi_y]=U$.

For $v\in U$, exactly $d_U(v)$ of its $s$ neighbors in either graph already lie in $U$. If $d_U(v)=s$, it needs neither $a$ nor $y$. If $d_U(v)=s-1$, it must meet $a$ in the first graph and $y$ in the second. These are the only possibilities, so
\[
       {\bf1}_{v\text{ meets }a}=s-d_U(v)={\bf1}_{v\text{ meets }y}.
\]
Thus $a$ and $y$ meet precisely the same members of $U$.
To get equality of their closed traces on $W$, we still need to show that $y$ meets $a$.

Choose one of the $s$ contacts of $y$ in $U$, say $u$.
In the record $\pi_u$ the occupants under $A$ are $W-u=(U-u)+a$.
Only $s-1$ of the original contacts remain, and Lemma~\ref{return} requires at least $s$. Hence $y$ meets $a$. The missing member $p(y)$ is therefore a representative in the sense of Definition~\ref{admissible}.
This proves
\begin{equation}\label{rep}
                         T_W(y)=T_W(p(y))\qquad(y\in L).
\end{equation}

\paragraph{Why does the comparison extend to a whole class?}
Let $x,y\in L$ and suppose $p(x)$ meets $p(y)$.
If $x\in W$, then $x=p(x)\in T_W(p(y))=T_W(y)$, and similarly if $y\in W$.
We may therefore assume that $x,y$ are distinct and both lie outside $W$.

By \eqref{rep}, $y$ meets exactly $s+1$ members of $W$, one of which is $p(x)$.
In $\pi_x$ the cell under $A$ is $W-p(x)$, so it contains exactly $s$ contacts of $y$.
Since $x\in L$, this cell is a target in $\pi_x$.
Choose one of those contacts, say $v$, and exchange $x$ with $v$.
The cell changes from $W-p(x)$ to $((W-p(x))-v)+x$. Again only $s-1$ contacts remain, and now it is the last assertion of Lemma~\ref{return} that supplies the missing contact. Thus $y$ meets $x$.

By Proposition~\ref{adj}, this proves admissibility. Equal traces give a clique, since two representatives with equal closed traces meet each other. The same implication gives the complete joins between classes.
In particular, all the inclusions in \eqref{reflect} now hold in the same family $L$, independently of the colorings in which we found them.
\end{proof}

\section{One incidence matrix for all the colorings}\label{count}

For $y\in R$ and $A\in\mathcal A$, put $M_{y,A}=1$ if $A$ is a target in $\pi_y$, and $M_{y,A}=0$ otherwise.
We read a row in one coloring, $\pi_y$.
Its sum is the number of tight groups there.
Reading down a column instead, its ones occur precisely at the omissions $y\in L_A$. These come from different records, but Theorem~\ref{mover} gives the adjacencies between them in the single graph $G[L_A]$.

Take $\lfloor N/s\rfloor$ groups of size $s\geq2$, putting the remaining colors in $C_0$.
Put
\[
             w_s(y)=N+\lfloor N/s\rfloor-d(y),\qquad
             \mu_s(X)=\sum_{y\in X}\frac1{w_s(y)}.
\]
Assume $w_s>0$ throughout $G$. We want each omission to contribute at least one, even though the rows need not contain the same number of ones. By \eqref{rows}, row $y$ has at least $w_s(y)$ ones. Giving each of them weight $1/w_s(y)$ therefore suffices, and column $A$ receives exactly $\mu_s(L_A)$.
Counting first by rows and then by columns gives
\begin{equation}\label{over}
 1+\sum_{A\in\mathcal A}|A|=|R|
 \leq\sum_{y\in R}\sum_{A\in\mathcal A}\frac{M_{y,A}}{w_s(y)}
 =\sum_{A\in\mathcal A}\mu_s(L_A).
\end{equation}
The columns $L_A$ may overlap, whereas the original cells $A$ partition $R\setminus\{x_0\}$.
Thus if each column has weight at most $|A|$, there is no room for the row of $x_0$.
In Example~\ref{seven}, $w_3(y)=6+2-6=2$. Both columns consist entirely of ones, so each has weight $7/2$, exceeding its original size by $1/2$. Together they account for the extra row exactly.

\subsection{Triples}

For triples, $|A|=3$ and $L_A$ is a clique. Thus a bound on the weight of each clique suffices, without any information on how the columns overlap.

\begin{corollary}[Clique criterion]\label{harm}
Let $N\geq2$ be an integer with $w_3>0$. If every clique $K$ satisfies
\[
                 \sum_{y\in K}\frac1{\lfloor4N/3\rfloor-d(y)}\leq3 ,
\]
then $\chi(G)\leq N$.
\end{corollary}
\begin{proof}
Use $\lfloor N/3\rfloor$ triples and put the remaining colors in $C_0$.
If $\chi(G)>N$, each $W_A$ induces $K_4$.
Since any two representatives meet, lifting makes $L_A$ a clique.
This is where we need the full comparison in \eqref{reflect}.
Two vertices meeting a common triangle need not meet each other.
The hypothesis gives $\mu_3(L_A)\leq3=|A|$ for every column, contradicting \eqref{over}.
This also covers $N=2$, when there are no columns.
\end{proof}

\begin{proof}[Proof of Theorem~\ref{reed}]
If $G$ has an edge, let $N$ be the right side of \eqref{quarter}. Then $N\geq2$, and for each $y$,
\[
 \frac{4N}{3}\geq d(y)+\left\lceil\frac{\omega(y)}{3}\right\rceil.
\]
Since the right side is an integer, taking the floor on the left gives $w_3(y)\geq\lceil\omega(y)/3\rceil$.
If $y$ belongs to a nonempty clique $K$, then $\omega(y)\geq |K|$, so $1/w_3(y)\leq3/|K|$.
Summing over $K$ gives $\mu_3(K)\leq3$, and Corollary~\ref{harm} applies.
Edgeless graphs satisfy \eqref{quarter} directly.
\end{proof}

\begin{example}\label{gain}
Take disjoint cliques $X,Y$ of order $6m$, $m\geq1$.
Between them add a star from $x\in X$ to $m+1$ vertices of $Y$, and a matching of size $4m-2$ disjoint from the star.
For $N=6m$, the degrees in $X$ are $7m$ at $x$, $6m$ at matched vertices and $6m-1$ elsewhere.
Thus
\[
                \mu_3(X)=\frac1m+\frac{4m-2}{2m}+\frac{2m+1}{2m+1}=3 .
\]
Each vertex in $Y$ has $w_3\geq2m$, so $\mu_3(Y)\leq3$. A clique meeting both sides is a matching edge or lies in $\{x\}\cup(N_G(x)\cap Y)$.
Its weight is at most $1/m+(m+1)/(2m)\leq2$.
Thus $\chi(G)=6m$ by Corollary~\ref{harm} and the clique $X$.
At $x$ alone, King's proposed local bound gives $6m+\lceil(m+1)/2\rceil$.
The weighted criterion retains the smaller contributions of the other vertices.
\end{example}

\subsection{Pairs and the two counts on an odd cycle}

Pairs give more groups, increasing the lower bound on each row sum. In return, $L_A$ need no longer be a clique. The representatives induce an odd cycle of length $h$, possibly a triangle, and deleting the omission leaves a target of size $h-1$.

\begin{corollary}[Odd cycle criterion]\label{odd}
Let $N\geq2$ be an integer with $w_2>0$.
If $\mu_2(L)\leq |W|-1$ whenever $(W,L)$ is admissible and $W$ induces an odd cycle in $G$, then $\chi(G)\leq N$.
\end{corollary}
\begin{proof}
Use pairs in \eqref{over}.
Each $W_A$ induces an odd cycle, $|A|=|W_A|-1$, and all traces are unchanged on passing from $F$ to $G$, since $F$ is induced.
\end{proof}

Let $\sigma=\sigma(G)$ be the largest size of a clique $K$ for which some $z\notin K$ satisfies
$\tfrac12|K|\leq |N_G(z)\cap K|<|K|$.
Put $\sigma=0$ if there is no such clique.

\begin{theorem}[Graph bound for pairs]\label{pairbound}
Let $N\geq2$ and $c\geq1$ be integers. If
\begin{equation}\label{pairconditions}
 \Lambda+c\leq\lfloor3N/2\rfloor,\qquad \omega\leq2c,\qquad
 \big(5\sigma\leq8c\quad\text{or}\quad5(\Lambda+1)\leq12c\big),
\end{equation}
then $\chi(G)\leq N$.
\end{theorem}
\begin{proof}
By \eqref{pairconditions}, $w_2(y)=\lfloor3N/2\rfloor-d(y)\geq c$. Consider an admissible pair $(W,L)$ as in Corollary~\ref{odd}.
Since $\mu_2(L)\leq |L|/c$, it suffices to prove $|L|\leq c(h-1)$, where $h=|W|$.
For $h=3$, Proposition~\ref{adj} makes $L$ a clique, so $|L|\leq\omega\leq2c$.

Let $W=(a_0,\ldots,a_{h-1})$ with $h\geq5$, indexing modulo $h$.
Its closed traces $\{a_{i-1},a_i,a_{i+1}\}$ are distinct.
Thus the nonempty sets
\[
       B_i=\{y\in L:T_W(y)=\{a_{i-1},a_i,a_{i+1}\}\}
\]
partition $L$.
By Proposition~\ref{adj}, $B_i\cup B_{i+1}$ is a clique.
If $|B_i|\geq|B_{i+1}|$, the outside vertex $a_{i-1}$ meets every member of $B_i$ and no member of $B_{i+1}$, by the displayed traces.
Otherwise use $a_{i+2}$.
Hence this clique has size at most $\sigma$.

On the other hand $B_{i-1}\cup B_i\cup B_{i+1}\subseteq N_G[a_i]$.
Summing the two bounds around the cycle, each class is counted twice in the first sum and three times in the second.
Consequently
\begin{equation}\label{twocounts}
                  2|L|\leq h\sigma,\qquad
                  3|L|\leq h(\Lambda+1).
\end{equation}
If $5\sigma\leq8c$, the first bound gives $|L|\leq4ch/5$.
If $5(\Lambda+1)\leq12c$, the second gives the same conclusion.
Since $h\geq5$, we have $4h/5\leq h-1$, as required.
\end{proof}

\begin{example}\label{pentexample}
Replace the vertices of a $5$-cycle by cliques of order $m$, joining consecutive cliques completely.
With one representative per clique in $W$ and all vertices in $L$, the pair is admissible.
Both counts in \eqref{twocounts} are exact, since $\sigma=2m$ and $\Lambda+1=3m$.

For $m=6$ we obtain the reverse comparison to Example~\ref{gain}.
Every vertex has degree $17$ and local clique number $12$, so King's proposed bound is $15$.
It is sharp, since independent sets have size at most two, and we can form fifteen independent pairs by matching the first three vertices in each class with the last three two classes ahead.
At $N=15$, however, $w_3=3$ throughout, so a $12$-clique has weight $4$ and Corollary~\ref{harm} does not apply.
\end{example}

\begin{corollary}[Local bound from pairs]\label{free}
For every finite simple graph $G$,
\[
 \chi(G)\leq\max_{v\in V(G)}
 \left\lceil\frac23\left(d(v)+\left\lceil\frac{5\omega(v)}8\right\rceil\right)\right\rceil .
\]
In particular, if $G$ is $K_4$-free, then $\chi(G)\leq\lceil2(\Lambda+2)/3\rceil$.
\end{corollary}
\begin{proof}
The edgeless case is immediate. Otherwise take $N$ equal to the displayed bound, so $N\geq2$ and $w_2(y)\geq\lceil5\omega(y)/8\rceil$.
For an admissible pair as in Corollary~\ref{odd}, a triangle makes $L$ a clique, giving $\mu_2(L)\leq8/5<2$.
For $h=|W|\geq5$, each $Q_i=B_i\cup B_{i+1}$ is a clique, so $w_2(y)\geq5|Q_i|/8$ for every $y\in Q_i$. Thus $\mu_2(Q_i)\leq8/5$. Each vertex belongs to exactly two of these cliques, whence
\[
             2\mu_2(L)=\sum_i\mu_2(Q_i)\leq 8h/5\leq 2(h-1).
\]
Apply Corollary~\ref{odd}. For $\omega\leq3$, the inner ceiling is at most two.
\end{proof}

For $K_4$-free graphs, Borodin and Kostochka, Catlin, and Lawrence \cite{BK,Catlin,Lawrence} obtained $\chi(G)\leq3(\Lambda+2)/4$.
Corollary~\ref{free} gives for this class the bound that Kostochka obtained for triangle-free graphs \cite{Kostochka,Rabern}.

\begin{corollary}[Large cliques]\label{dense}
If $5(\Lambda+1)\leq6\omega$ or $5\sigma\leq4\omega$, then
\[
               \chi(G)\leq\left\lceil\frac23\left(\Lambda+
                                     \left\lceil\frac{\omega}2\right\rceil\right)\right\rceil .
\]
\end{corollary}
\begin{proof}
For $G$ with an edge, take $c=\lceil\omega/2\rceil$ and the stated $N$ in \eqref{pairconditions}.
Then $N\geq2$ and $\lfloor3N/2\rfloor\geq\Lambda+c$.
The edgeless case is immediate.
\end{proof}

Rabern \cite{Hit} and King \cite{HitKing} found independent sets meeting all maximum cliques for $\omega\geq3(\Lambda+1)/4$ and $\omega>2(\Lambda+1)/3$, respectively.
The first hypothesis of Corollary~\ref{dense} lies in both ranges, but deleting such a set need not preserve the ratio.
The alternative involving $\sigma$ requires no lower bound on this ratio.

\section{Equality in the Berge--F\"uredi bound}\label{uniform}

Return to a linear $k$-uniform $H$, where $k\geq4$, and put
\[
              N=(k-1)\Delta,\qquad K=k(k-1),\qquad \nu=K+1.
\]
We take $N$ one below the conjectured bound to determine when the extra color is needed. For triples it suffices to bound the size of an intersecting family. For pairs we also need to know how an outside hyperedge can meet such a family.

\subsection{The deficit of an intersecting family}

Let $\mathcal I$ be a nonempty pairwise intersecting family of hyperedges.
If they have a common vertex, we call $\mathcal I$ a \emph{star}, and $|\mathcal I|\leq\Delta$.
Otherwise, at any vertex $u$, the members through $u$ meet a member avoiding $u$ in distinct vertices.
Hence their number $d_{\mathcal I}(u)$ is at most $k$.
For each $e\in\mathcal I$, counting the other members at their unique intersections with $e$ gives
\begin{equation}\label{deficit}
             \nu-|\mathcal I|=\sum_{u\in e}\big(k-d_{\mathcal I}(u)\big)\geq0.
\end{equation}
Thus $\omega(G_H)\leq\max\{\Delta,\nu\}$.
If $|\mathcal I|=\nu$ in the nonstar case, every vertex in the union has degree $k$ in $\mathcal I$, so there are $\nu$ vertices.
Since $\nu\binom{k}{2}=\binom{\nu}{2}$ and no pair is repeated, every two vertices belong to a unique hyperedge.
Thus any two vertices determine one hyperedge and any two hyperedges meet in one vertex. These are the incidences of a projective plane of order $k-1$. If $\Delta=k$, all its vertices already have full degree, so it is a component.

For $\Delta=k+1$, each vertex of a plane belongs to at most one further hyperedge.
Coloring the exterior first therefore forbids at most one color at each vertex of the plane.

\begin{lemma}[Extension over a plane]\label{planeextension}
On a projective plane $\mathcal P$ of order $k-1$, prescribe at each vertex $u$ a set $P(u)$ of at most one forbidden color from a set $C$ of $k^2-1$ colors.
We can give the plane hyperedges distinct colors, each $e$ receiving a color in $C\setminus P(e)$, where $P(e)=\bigcup_{u\in e}P(u)$.
\end{lemma}
\begin{proof}
If this fails, by Hall's theorem \cite{Hall} some nonempty $\mathcal T\subseteq\mathcal P$ has fewer than $|\mathcal T|$ available colors in total.
Each hyperedge has at least $k^2-1-k=\nu-2$ choices, so $|\mathcal T|\geq \nu-1$.
Taking complements, at least $|C|-|\mathcal T|+1\geq k-1$ colors are forbidden on every member of $\mathcal T$.
By \eqref{forbidden}, each corresponding $X_c=\{u:c\in P(u)\}$ meets at least $\nu-1$ plane hyperedges, and these sets are disjoint.

\emph{We claim that a set $X$ meeting at least $\nu-1$ plane hyperedges has size at least $k$, with equality only for a plane hyperedge.}
Indeed, $k-1$ vertices meet at most $k+(k-2)(k-1)<\nu-1$ hyperedges, since each vertex after the first shares a hyperedge with it.
If $|X|=k$ and $X$ is not a hyperedge, choose a plane hyperedge $f$ through two of its vertices.
Put $m=|X\cap f|$, so $2\leq m\leq k-1$.
The $m$ vertices on $f$ meet $1+m(k-1)$ hyperedges.
Each remaining vertex shares a distinct hyperedge with each of these $m$ vertices and hence adds at most $k-m$.
The total is at most
\[
       1+m(k-1)+(k-m)^2=\nu-(m-1)(k-m)\leq \nu-(k-2)<\nu-1,
\]
where the product is smallest at the endpoints and $k\geq4$.

Now $k-1$ disjoint sets $X_c$ occupy at least $k(k-1)=\nu-1$ of the $\nu$ vertices.
At least $k-2\geq2$ of them therefore have size $k$, giving two disjoint plane hyperedges, a contradiction.
\end{proof}

\subsection{How an outside hyperedge meets an intersecting family}

\begin{lemma}\label{rigidity}
Let $\mathcal I$ be a pairwise intersecting family without a common vertex, and let $\mathcal D\subseteq\mathcal I$ have more than $k$ members.
If a hyperedge outside $\mathcal I$ meets all of $\mathcal D$, then $|\mathcal I|\leq K$, with at most one such hyperedge when equality holds.
\end{lemma}
\begin{proof}
Let $t$ be such a hyperedge.
For $u\in t$, some $f\in\mathcal D$ avoids $u$, since $d_{\mathcal I}(u)\leq k<|\mathcal D|$.
Write $\{z\}=t\cap f$. The members of $\mathcal I$ through $u$ meet $f$ in distinct vertices, none at $z$, since that would give a second intersection with $t$.
Thus $d_{\mathcal I}(u)\leq k-1$, and each $e\in\mathcal D$ has a positive summand in \eqref{deficit} at $e\cap t$.

If $|\mathcal I|=K$, each $e\in\mathcal D$ has exactly one vertex of degree $k-1$ in $\mathcal I$, which must lie on $t$.
At most $k-1$ members prescribe the same vertex, so at least two vertices are prescribed, determining $t$.
\end{proof}

For $k=4$ it follows that $\sigma(G_H)\leq12$. Indeed, let an outside hyperedge meet at least half, but not all, of a clique $\mathcal I$. If $\mathcal I$ is a star, the outside hyperedge avoids its center and meets at most four members, one per vertex. Thus $|\mathcal I|\leq8$. For a nonstar with more than eight members the outside hyperedge meets more than four of them, so Lemma~\ref{rigidity} applies.

\begin{lemma}\label{window}
For $k=4$, if $(W,L)$ is admissible in $G_H$ and $W$ induces a $5$-cycle, then $|L|\leq27$.
\end{lemma}
\begin{proof}
Use the classes $B_i$ of Theorem~\ref{pairbound}. Each consecutive union has size at most $\sigma\leq12$. If all five have size at most eleven, then $2|L|\leq55$ and we are done.

Otherwise orient the cycle so that $\mathcal I=B_i\cup B_{i+1}$ has size twelve and $|B_i|\geq6$. The representative $a_{i-1}$ meets all of $B_i$ and none of $B_{i+1}$, so the star case above is impossible. By lifting, \emph{every} member of $B_{i-1}$ meets all of $B_i$. Lemma~\ref{rigidity} with $\mathcal D=B_i$ allows only one such outside hyperedge, whence $|B_{i-1}|=1$. The other four classes split into two consecutive pairs, giving $|L|\leq1+12+12=25$.
\end{proof}

\subsection{When the extra color is needed}

\begin{proof}[Proof of Theorem~\ref{main}]
If $E=\varnothing$ the result is immediate. Otherwise $N\geq1$.
By \eqref{degrees}, $\Delta(G_H)\leq k(\Delta-1)=N+\Delta-k$.
For $\Delta<k$ greedy coloring gives $q(H)\leq N$.
For $\Delta=k$, $N=k(k-1)\geq12$, so Brooks' theorem gives the same bound componentwise unless there is a clique of order $N+1=\nu$.
Such a clique cannot be a star, so by \eqref{deficit} it gives a plane component.
The plane requires $N+1$ colors, and greedy coloring suffices with that many.

Suppose $\Delta>k$ and choose a minimal subfamily requiring more than $N$ colors. Let $F$ be its intersection graph and put $d=\Delta-k$, keeping $\Delta$ fixed. In applying the criteria to $F$ we compute the weights with degrees in $F$.

\emph{Triples.} For $e\in V(F)$,
\[
  3w_3(e)\geq 3\left\lfloor\frac{4N-3k(\Delta-1)}3\right\rfloor
          =3\left\lfloor\frac{K+(k-4)d}{3}\right\rfloor .
\]
We need the right side to reach $\omega(F)\leq\max\{\Delta,\nu\}$. For $k\geq5$ it is at least $K+d-2\geq\Delta$. It reaches $\nu=K+1$ whenever $(k-4)d\geq3$, since rounding loses at most two. For $k=5$ it already reaches $21=\nu$ at $d=1$. Thus the only exceptions to this estimate are $(k,\Delta)=(6,7)$ and the cases $k=4$.

At $(6,7)$ and $(4,5)$ the display gives exactly $K$. Here $\Delta=k+1$, so a plane in the minimal subfamily could be deleted, the remainder colored with $N=k^2-1$ colors, and the coloring extended by Lemma~\ref{planeextension}. Thus $\omega(F)\leq K$ in these two cases. In every case just treated, $3w_3(e)\geq\omega(F)$ for each $e$, so every clique has weight at most three. Corollary~\ref{harm} applied to $F$ gives a contradiction.

\emph{Pairs.} For $k=4$ the estimate for triples stays at twelve as $\Delta$ grows. For $\Delta\geq6$, pairs give
\[
 w_2(e)\geq\lfloor9\Delta/2\rfloor-4(\Delta-1)=4+\lfloor\Delta/2\rfloor=:c\geq7.
\]
We have $\omega(F)\leq\max\{\Delta,13\}\leq2c$ and $\sigma(F)\leq12$, since $F$ is induced in $G_H$. If $\Delta\geq8$, then $c\geq8$ and $5\sigma(F)\leq60\leq8c$, so Theorem~\ref{pairbound} applies.

For $\Delta=6,7$ we have $c=7$. Take an admissible pair $(W,L)$ in $F$, with $W$ inducing an odd cycle of length $h$. A triangle gives $|L|\leq13\leq14$. For $h\geq7$, \eqref{twocounts} gives $|L|\leq6h\leq7(h-1)$. Only $h=5$ remains, where the same count gives thirty and we need twenty-eight. Lemma~\ref{window} gives at most twenty-seven, since admissibility is unchanged in $G_H$.

Thus $\mu_2(L)\leq|L|/7\leq h-1$ in all three cases, contradicting Corollary~\ref{odd}. This proves that the extra color is needed precisely in the stated projective plane case.

\end{proof}

\section*{Supplementary material}

All numbered results of this paper have been formalized in Lean~4 with Mathlib;
the code is available at \url{https://github.com/tjmurff/palette-orders}.

\section*{Acknowledgements and use of AI}

The techniques involving induced vertex coloring, the equivalence classes of vertices with equal palettes, and the derived hypergraphs were introduced in earlier work by the authors \cite{MA}. The key suggestion involving triangles used in this paper came from a proposal by Murff,  moving a color carried by a single hyperedge and probing which inclusions, after restriction, could be recovered in the original palette order. The authors formulate this question for the hyperedges carrying the colors in \eqref{reflect}. We used ChatGPT for brainstorming the above strategy, proof development, and assisting with the write-up. Claude Code helped with developing and testing the Lean code.  The authors take full responsibility for the contents of this manuscript.

\begingroup\footnotesize\raggedright

\endgroup

\begin{thebibliography}{99}
\setlength{\itemsep}{1pt}\setlength{\parsep}{0pt}
\bibitem{Berge} C. Berge, Motivations and history of some of my conjectures, \emph{Discrete Math.} \textbf{165--166} (1997), 61--70.
\bibitem{BK} O. V. Borodin and A. V. Kostochka, On an upper bound of a graph's chromatic number, depending on the graph's degree and density, \emph{J. Combin. Theory Ser. B} \textbf{23} (1977), 247--250.
\bibitem{BPP} M. Bonamy, T. Perrett and L. Postle, Colouring graphs with sparse neighbourhoods: Bounds and applications, \emph{J. Combin. Theory Ser. B} \textbf{155} (2022), 278--317.
\bibitem{BFH} A. Bretto, A. Faisant and F. Hennecart, About Berge--F\"uredi's conjecture on the chromatic index of hypergraphs, \emph{C. R. Math.} \textbf{363} (2025), 323--328. \href{https://doi.org/10.5802/crmath.739}{doi:10.5802/crmath.739}.
\bibitem{Brooks} R. L. Brooks, On colouring the nodes of a network, \emph{Proc. Cambridge Philos. Soc.} \textbf{37} (1941), 194--197.
\bibitem{Catlin} P. A. Catlin, A bound on the chromatic number of a graph, \emph{Discrete Math.} \textbf{22} (1978), 81--83.
\bibitem{CR} D. W. Cranston and L. Rabern, Graphs with $\chi=\Delta$ have big cliques, \emph{SIAM J. Discrete Math.} \textbf{29} (2015), 1792--1814.
\bibitem{DP} M. Delcourt and L. Postle, On the list coloring version of Reed's conjecture, \emph{Electron. Notes Discrete Math.} \textbf{61} (2017), 343--349.
\bibitem{Furedi} Z. F\"uredi, The chromatic index of simple hypergraphs, \emph{Graphs Combin.} \textbf{2} (1986), 89--92.
\bibitem{Hall} P. Hall, On representatives of subsets, \emph{J. London Math. Soc.} \textbf{10} (1935), 26--30.
\bibitem{HJK} E. Hurley, R. de Joannis de Verclos and R. J. Kang, An improved procedure for colouring graphs of bounded local density, \emph{Adv. Combin.} (2022), Paper No.~7. \href{https://arxiv.org/abs/2007.07874}{arXiv:2007.07874}.
\bibitem{Kahn} J. Kahn, Asymptotically good list-colorings, \emph{J. Combin. Theory Ser. A} \textbf{73} (1996), 1--59.
\bibitem{EFL} D. Y. Kang, T. Kelly, D. K\"uhn, A. Methuku and D. Osthus, A proof of the Erd\H{o}s--Faber--Lov\'asz conjecture, \emph{Ann. of Math.} \textbf{198} (2023), 537--618.
\bibitem{KP} T. Kelly and L. Postle, A local epsilon version of Reed's conjecture, \emph{J. Combin. Theory Ser. B} \textbf{141} (2020), 181--222. \href{https://doi.org/10.1016/j.jctb.2019.08.001}{doi:10.1016/j.jctb.2019.08.001}. Corrected version, \href{https://arxiv.org/abs/1911.02672v2}{arXiv:1911.02672v2}.
\bibitem{KingThesis} A. D. King, \emph{Claw-free graphs and two conjectures on $\omega$, $\Delta$, and $\chi$}, Ph.D. thesis, McGill University, 2009.
\bibitem{HitKing} A. D. King, Hitting all maximum cliques with a stable set using lopsided independent transversals, \emph{J. Graph Theory} \textbf{67} (2011), 300--305.
\bibitem{KR} A. D. King and B. A. Reed, A short proof that $\chi$ can be bounded $\varepsilon$ away from $\Delta+1$ toward $\omega$, \emph{J. Graph Theory} \textbf{81} (2016), 30--34.
\bibitem{Kostochka} A. V. Kostochka, A modification of a Catlin's algorithm, \emph{Methods and Programs of Solutions Optimization Problems on Graphs and Networks} \textbf{2} (1982), 75--79 (in Russian).
\bibitem{KRS} A. V. Kostochka, L. Rabern and M. Stiebitz, Graphs with chromatic number close to maximum degree, \emph{Discrete Math.} \textbf{312} (2012), 1273--1281.
\bibitem{Lawrence} J. Lawrence, Covering the vertex set of a graph with subgraphs of smaller degree, \emph{Discrete Math.} \textbf{21} (1978), 61--68.
\bibitem{Lovasz} L. Lov\'asz, On decomposition of graphs, \emph{Studia Sci. Math. Hungar.} \textbf{1} (1966), 237--238.
\bibitem{Mozhan} N. N. Mozhan, Chromatic number of graphs with a density that does not exceed two-thirds of the maximum degree, \emph{Metody Diskret. Anal.} \textbf{39} (1983), 52--65 (in Russian).
\bibitem{MA} T. Murff and X. D. Arsiwalla, Upper bounds on the chromatic index of linear hypergraphs, \href{https://arxiv.org/pdf/2510.07494}{arXiv:2510.07494}.
\bibitem{PS} N. Pippenger and J. Spencer, Asymptotic behavior of the chromatic index for hypergraphs, \emph{J. Combin. Theory Ser. A} \textbf{51} (1989), 24--42.
\bibitem{Half} L. Rabern, At least half of all graphs satisfy $\chi\leq\frac14\omega+\frac34\Delta+1$, \href{https://arxiv.org/abs/0708.2956}{arXiv:0708.2956}.
\bibitem{Hit} L. Rabern, On hitting all maximum cliques with an independent set, \emph{J. Graph Theory} \textbf{66} (2011), 32--37.
\bibitem{Rabern} L. Rabern, Destroying noncomplete regular components in graph partitions, \emph{J. Graph Theory} \textbf{72} (2013), 123--127.
\bibitem{Reed} B. Reed, $\omega$, $\Delta$, and $\chi$, \emph{J. Graph Theory} \textbf{27} (1998), 177--212.

\end{thebibliography}
\end{document}